\documentclass[preprint,12pt]{elsarticle}

\usepackage[english]{babel}
\usepackage{amsfonts,amsmath,amssymb}
\usepackage{amsthm}
\usepackage{placeins}
\usepackage{float}
\usepackage{algorithm}
\usepackage{algpseudocode}
\usepackage{graphicx}
\usepackage{epstopdf}
\usepackage{epsfig}
\usepackage{fancyhdr}
\usepackage{graphics}
\usepackage{xcolor}
\colorlet{red}{black}
\newcommand{\rev}[1]{\textcolor{red}{#1}}

\definecolor{JFIblue}{RGB}{0,128,172}

\usepackage[
    colorlinks=true,
    linkcolor=JFIblue,
    citecolor=JFIblue,
    urlcolor=JFIblue,
    breaklinks=true
]{hyperref}

\newcommand{\doi}[1]{\textcolor{black}{doi:}\href{https://doi.org/#1}{#1}}

\newcommand{\R}{\mathbb{R}}
\newcommand{\inner}[2]{\left\langle #1,#2\right\rangle}
\newcommand{\tr}{\operatorname{tr}}
\newcommand{\normF}[1]{\left\|#1\right\|_F}
\newcommand{\norm}[1]{\left\|#1\right\|}
\newcommand{\normtwo}[1]{\left\|#1\right\|_2}
\newcommand{\detm}{\det}

\newtheorem{theorem}{Theorem}[section]

\theoremstyle{remark}
\newtheorem{remark}[theorem]{Remark}
\newtheorem{example}[theorem]{Example}

\journal{Journal of the Franklin Institute}

\begin{document}

\begin{frontmatter}

\title{An Iterative Algorithm With Optimal Parameters for Symmetric Solution Of Generalized Sylvester Matrix Equation}

\tnotetext[1]{This work was partially supported by the National Natural Science Foundation of China (12671444), and Guangdong Basic and Applied Basic Research Foundation (2026A1515012144).}

\author {Ziqin Chen $^{a,b}$}
\author {Xuesong Chen  $^{a,b,}$ \corref{cor1}}

\affiliation[a]
{
	organization={School of Mathematics and Statistics, Guangdong University of Technology},
	postcode={510520},
	city={Guangzhou},
	country={PR China}
}

\affiliation[b]
{
	organization={Institute of Mathematics and Interdisciplinary Sciences, Guangdong University of Technology},
	postcode={510006},
	city={Guangzhou},
	country={PR China}
}

\ead{chenxs@gdut.edu.cn}  
\cortext[cor1]{Corresponding author}

%\author[aff1]{Ziqin Chen}
%\ead{2894100255@qq.com}
%\author[aff1]{Xuesong Chen\corref{cor1}}
%\ead{chenxs@gdut.edu.cn}
%\affiliation[aff1]{organization={School of Mathematics and Statistics, Guangdong University of Technology},
%                  city={Guangzhou},
%                  country={China}}

\begin{abstract}
This paper is concerned with the least-squares approximation of the generalized Sylvester matrix equation $AXB+CXD=E$ under the symmetry constraint $X=X^T$. An iterative algorithm with optimal parameters (IAOP) for the generalized Sylvester matrix equations is proposed for computing the least-squares symmetric approximation \rev{without explicitly forming the Kronecker-product linear system}. At each iteration, a projected gradient direction and an auxiliary direction generated from the previous update are constructed in the symmetric matrix subspace, and the residual norm is minimized over the subspace spanned by these directions. Except for the initial step and possible degenerate cases, this gives a two-parameter optimal update. The resulting iteration preserves symmetry exactly and gives the best residual reduction available in the chosen local search space. The projected gradient associated with the restricted linear operator is derived, explicit formulas for the optimal parameters are obtained, and the monotonic decrease of the residual norm is proved. Under the injectivity of the restricted operator, global convergence to the unique least-squares symmetric solution is established. \rev{Numerical experiments verify the computed least-squares symmetric solution independently, compare IAOP with properly specified projected-gradient, exact-line-search, and heavy-ball baselines, and examine its behavior on a larger matrix-form test.}

\end{abstract}


\end{frontmatter}

\section{Introduction} \label{intro-sec}

Linear matrix equations are fundamental in numerical linear algebra, systems theory, and scientific computing. In this paper, we consider the generalized Sylvester matrix equation
\begin{equation}
    AXB+CXD=E,
    \label{eq:intro_sylvester}
\end{equation}
where \(A,B,C,D\), and \(E\) are given real matrices and \(X\) is the unknown matrix. Compared with solving the vectorized linear system
\[
    \left(B^T\otimes A+D^T\otimes C\right)\operatorname{vec}(X)=\operatorname{vec}(E),
\]
matrix-form algorithms retain the original two-sided structure of the problem and avoid explicitly forming large Kronecker coefficient matrices. This feature is particularly useful when the coefficient matrices are large or when the desired solution is required to satisfy additional structural constraints.
The symmetry constraint on the unknown matrix is not merely a mathematical convenience but reflects the physical nature of the underlying models. In self-adjoint discretizations of partial differential equations and in linear dynamic systems, the quantities of interest—such as stiffness matrices and controllability Gramians—are inherently symmetric \cite{Simoncini2016,Antoulas2005}. \rev{When measurement noise, model perturbations, or structural incompatibility make an exact symmetric solution unavailable, minimizing the residual over the symmetric subspace provides a natural constrained least-squares formulation \cite{Bjorck1996}.}

Several related matrix equations have been studied in matrix form. Ding et al. investigated iterative solutions of generalized Sylvester matrix equations by using the hierarchical identification principle, and Ke and Ma developed alternating direction methods for the Sylvester-type matrix equation \(AXB+CX^TD=E\) \cite{Ding2008,Ke2017}. Constrained matrix least-squares problems have also been considered. Pan and Lei studied an iterative method for the least-squares problem of a matrix equation with a tridiagonal matrix constraint \cite{PanLei2012}. Piccinini and Simoncini developed a truncated LSQR method for matrix least-squares problems of the form \(\min_X\|AXB+CXD-F\|_F\) \cite{Piccinini2025}. For general sparse linear least-squares problems, Fong and Saunders proposed the LSMR iterative algorithm \cite{Fong2011}. Quaternion matrix equations have also been investigated. Wang et al. studied the quaternion matrix equation \(AXB+CYD=E\), and Yuan and Wang considered two special kinds of least-squares solutions for the quaternion matrix equation \(AXB+CXD=E\) \cite{WangZhangYu2008,YuanWang2012}.

A practically important situation occurs when the unknown matrix is required to be symmetric. Symmetric matrices arise naturally in covariance estimation, Gramian-type computations, energy matrices, self-adjoint discretizations, and inverse problems. However, even if \eqref{eq:intro_sylvester} has an exact solution in the full matrix space, that solution may not be symmetric. Moreover, in the presence of modelling errors, noisy data, or incompatible structural constraints, an exact symmetric solution may not exist. The appropriate task is then to compute the least-squares symmetric approximation
\begin{equation}
    \min_{X\in\mathcal S^n}
    \frac12\|AXB+CXD-E\|_F^2,
    \qquad
    \mathcal S^n=\{X\in\mathbb R^{n\times n}:X=X^T\}.
    \label{eq:intro_lssym}
\end{equation}
This problem is different from the unconstrained generalized Sylvester equation and also from simply projecting an unconstrained solution onto \(\mathcal S^n\), because the residual is measured after applying the full two-sided linear operator.
\rev{If an application additionally requires positive semidefiniteness, one must impose \(X=X^T\) together with \(z^TXz\ge0\) for every \(z\in\mathbb R^n\). This defines a cone-constrained problem rather than the linear symmetry-constrained problem considered here.}

Structured symmetric matrix equations and their approximation problems have been studied from several viewpoints. For the matrix equation \(AXB=C\), Peng et al. proposed an iteration method for symmetric solutions and the corresponding optimal approximation solution, while Liao and Lei studied the optimal approximate solution over symmetric matrices \cite{Peng2005,Liao2007}. Huang et al. considered the minimum residual problem and the matrix nearness problem for symmetric and anti-symmetric matrices, and Xie et al. investigated least-squares symmetric solutions of \(AXB=C\) with a norm inequality constraint \cite{Huang2007,Xie2016}. Zhao et al. studied least-squares \((P,Q)\)-orthogonal symmetric solutions of a matrix equation and the corresponding optimal approximation problem \cite{ZhaoChenLiu2010}. For the pair of matrix equations \(AXB=E\) and \(CXD=F\), Chen et al. proposed an LSQR iterative method for common symmetric solutions, and Li et al. developed a new algorithm for symmetric solutions \cite{Chen2010,Li2018}.

More directly related to \eqref{eq:intro_lssym}, Yuan et al. developed numerical algorithms for the least-squares symmetric problem of the matrix equation \(AXB+CXD=E\) \cite{Yuan2019}. For Sylvester-type equations with symmetry constraints, Huang and Ma derived the MINIRES algorithm for symmetric least-squares solutions of a class of Sylvester matrix equations \cite{Huang2017}. Hajarian computed symmetric solutions of general Sylvester matrix equations by using a Lanczos version of the biconjugate residual algorithm \cite{Hajarian2018}. These works show that symmetry-preserving algorithms are important when the required solution is restricted to a structured matrix subspace.

Another important line of research is based on gradient-type iterations. For generalized Sylvester matrix equations, Ding et al. used the hierarchical identification principle to construct iterative solutions \cite{Ding2008}. For generalized Sylvester-transpose matrix equations, Kittisopaporn and Chansangiam proposed a gradient-descent iterative algorithm for approximated least-squares solutions, and Tansri and Chansangiam developed a conjugate-gradient algorithm for least-squares solutions \cite{Kittisopaporn2021,Tansri2022}. Xie and Ma proposed an accelerated gradient-based iterative algorithm for a class of generalized Sylvester-transpose matrix equations \cite{Xie2016a}. Huang and Cui studied modified and accelerated relaxed gradient-based iterative algorithms for complex conjugate and transpose matrix equations \cite{Huang2024}. Huang and Ma constructed an iterative algorithm for the least Frobenius norm least-squares solution of a class of generalized coupled Sylvester-transpose linear matrix equations \cite{Huang2018}. For quaternion matrix equations, Beik and Ahmadi-Asl proposed an iterative algorithm for \(\eta\)-Hermitian and \(\eta\)-anti-Hermitian least-squares solutions \cite{BeikAhmadiAsl2015}.

\rev{Recent related studies include an iterative approach for constrained systems of linear matrix equations \cite{Shirilord2024Constrained}, parameter-free gradient methods for coupled matrix equations \cite{Shirilord2025ParameterFree}, an iterative scheme for a class of generalized Sylvester matrix equations \cite{Dehghan2024AUT}, and gradient-based methods for complex matrix systems with an image-restoration application \cite{Shirilord2025Image}. These works are complementary to the present study, which focuses specifically on least-squares approximation over the symmetric subspace for \(AXB+CXD=E\).}

These gradient-type and Krylov-type methods are attractive because they are usually easy to implement and require only matrix operations. For instance, based on standard gradient updating paths, a class of relaxed gradient iterative algorithms with two iterative factors was proposed to improve the convergence performance of Sylvester-like matrix equations \cite{ChenChen2022JFI}. For more complex multi-variable structural configurations, the conjugate gradient-based iterative frameworks were also successfully expanded to solve generalized periodic coupled equations \cite{ChenChen2022CGB}. Nevertheless, many classical gradient-type schemes update the approximation along a single search direction, or use parameters that are fixed or chosen from conservative convergence conditions. Consequently, their convergence may become slow when the associated linear operator is ill-conditioned.

The optimal stepwise optimization based approach was recently proposed for generalized linear matrix equations \cite{Shirilord2025}. This parameter-optimization viewpoint is relevant to the design of efficient matrix-form iterations, because it suggests improving each update by using locally optimized parameters rather than relying only on a fixed or one-dimensional step. However, the existing optimal stepwise optimization framework does not directly address the symmetric least-squares problem \eqref{eq:intro_lssym}. The symmetry constraint changes both the admissible search directions and the adjoint operator, and convergence has to be established on the restricted symmetric subspace rather than on the full matrix space.

\rev{Relative to the existing symmetric-solution and least-squares methods in \cite{Yuan2019,Huang2017,Hajarian2018}, the present method is distinguished by deriving the search direction from the restricted least-squares gradient on \(\mathcal S^n\) and by optimizing a two-direction local update at each step. Relative to the OSO framework in \cite{Shirilord2025}, the local search uses the projected negative gradient together with the previous symmetric increment. Thus, the contribution claimed here is the symmetry-restricted matrix formulation and its local parameter optimization, rather than a generic new two-term Krylov principle.}

Motivated by these observations, this paper proposes an iterative algorithm with optimal parameters for computing the least-squares symmetric approximation of \eqref{eq:intro_sylvester}. The method works directly in matrix form and preserves the symmetry of the iterate at every step. At each iteration, a projected gradient direction is constructed in \(\mathcal S^n\), and an auxiliary symmetric direction generated from the previous update is used to enlarge the local search space. Except for the initial and degenerate cases, the method produces a two-parameter optimal update. The step-size parameters are determined by minimizing the Frobenius norm of the next residual over the current local search subspace.

The main contributions of this paper are as follows. First, the least-squares symmetric approximation of \(AXB+CXD=E\) is formulated through the restricted linear operator on \(\mathcal S^n\), and the corresponding projected gradient is derived explicitly. Second, IAOP is constructed by combining the projected gradient direction with an auxiliary direction generated from the previous update, and closed-form formulas for the optimal step-size parameters are obtained from a local residual minimization problem. Third, monotonic residual reduction and global convergence are proved under an injectivity condition on the restricted operator. \rev{The numerical section independently verifies the computed symmetric least-squares solution, uses properly specified baselines, and includes a scalability test within the same matrix-equation setting.}

\rev{The remainder of this paper is organized as follows. Section~2 introduces notation and preliminary results. Section~3 presents IAOP for the symmetric least-squares approximation problem and its convergence analysis. Section~4 reports numerical experiments. Section~5 concludes the paper.}

\section{Preliminaries and Notation}
Throughout this paper, \(\R^{n\times n}\) denotes the space of all real \(n\times n\) matrices. For matrices \(M,N\in\R^{n\times n}\), the \rev{Frobenius inner product and the associated Frobenius norm} are defined by
\[
\inner{M}{N}=\tr(M^TN),
\qquad
\normF{M}=\sqrt{\inner{M}{M}}.
\]
For a vector \(x\), \(\normtwo{x}\) denotes the Euclidean norm. The vectorization operator is denoted by \(\operatorname{vec}(\cdot)\), and \(\otimes\) denotes the Kronecker product.

 Define the linear operator
\[
\mathcal L:\R^{n\times n}\rightarrow\R^{n\times n},
\qquad
\mathcal L(X)=AXB+CXD.
\]
Then \eqref{eq:intro_sylvester} can be written compactly as \(\mathcal L(X)=E\).
Using the identity \(\operatorname{vec}(AXB)=(B^T\otimes A)\operatorname{vec}(X)\), the matrix representation of \(\mathcal L\) under vectorization is \(M=B^T\otimes A+D^T\otimes C,\qquad \operatorname{vec}(\mathcal L(X))=M\operatorname{vec}(X)\). Consequently, the full-space equation \eqref{eq:intro_sylvester} admits a unique solution in \(\R^{n\times n}\) if \(\detm\left(B^T\otimes A+D^T\otimes C\right)\ne0\). Equivalently, \(M\) is nonsingular.

Let
\begin{equation}
\mathcal S^n=\{X\in\R^{n\times n}:X=X^T\}
    \label{eq:two1}
\end{equation}
and
\[
\mathcal A^n=\{X\in\R^{n\times n}:X=-X^T\}
\]
denote the subspaces of symmetric and skew-symmetric matrices, respectively. For any \(Z\in\R^{n\times n}\), define \(P(Z)=\frac12(Z+Z^T)\). Then \(P\) is the orthogonal projection from \(\R^{n\times n}\) onto \(\mathcal S^n\) with respect to the Frobenius inner product. Moreover, every \(Z\in\R^{n\times n}\) admits the orthogonal decomposition \(Z=P(Z)+\bigl(Z-P(Z)\bigr)\), where \(P(Z)\in\mathcal S^n, Z-P(Z)\in\mathcal A^n\), and hence \(\inner{P(Z)}{Z-P(Z)}=0\).

Since the main purpose of this paper is to compute a symmetric approximation when an exact symmetric solution may not exist, we also introduce the restricted operator
\begin{equation}
\mathcal L_S:\mathcal S^n\rightarrow\R^{n\times n},
\qquad
\mathcal L_S(X)=AXB+CXD,
\qquad X\in\mathcal S^n.
\label{eq:two2}
\end{equation}

\rev{The convergence analysis in Section~\ref{sec:method} is carried out under the standing assumption that the restricted operator \(\mathcal L_S\) is injective on \(\mathcal S^n\). This injectivity is an explicit hypothesis of the convergence theorem; structural conditions on \(A,B,C,D\) that guarantee it are not investigated in this paper.}

\section{Optimal Symmetric Approximate Solution}
\label{sec:method}
In this section, we focus on computing the symmetric solution of \eqref{eq:intro_sylvester}, where the solution is sought in \eqref{eq:two1} and the restricted linear operator $\mathcal{L}_S(X)$ is defined in \eqref{eq:two2}. Then the optimal symmetric approximation problem can be formulated as the following constrained minimization:
\begin{equation}
\min_{X \in \mathcal S^n} f(X)
=
\frac{1}{2} \normF{\mathcal L_S(X)-E}^2.
\label{eq:four2}
\end{equation}
If $X_{\mathrm{sym}}^* \in \mathcal S^n$ satisfies
\begin{equation}
X_{\mathrm{sym}}^*
=
\operatorname*{arg\,min}_{X \in \mathcal S^n}
\frac{1}{2}\normF{AXB+CXD-E}^2,
\label{eq:four3}
\end{equation}
then $X_{\mathrm{sym}}^*$ is referred to as the optimal symmetric approximation solution of the generalized Sylvester matrix equation. Starting from a symmetric initial matrix $X_{0}\in\mathcal S^n$, we set the auxiliary direction to zero in the first iteration. From the second iteration onward, the auxiliary direction is generated from the previous update. The resulting iterative scheme preserves symmetry at each step and minimizes the residual norm over a search subspace of dimension at most two. Specifically, the iteration is defined as
\begin{equation}
X_{k+1}=X_{k}+\eta _{k}V_{k}+\theta _{k}W_{k},
\label{eq:four4}
\end{equation}
where the symmetric search directions in $\mathcal S^n$ are defined as
\begin{align}
V_k &= -\nabla_{S} f(X_k), \label{eq:four5}\\
W_k &=
\begin{cases}
\mathbf{0}, & k=0,\\
P(X_k-X_{k-1}), & k\geq 1.
\end{cases}
\label{eq:four6}
\end{align}
and $\eta_{k},\theta_{k}\in\R$ are step-size parameters determined by minimizing the residual norm at the current iteration.

{\color{red}
The symmetry of the iterates follows directly from the construction. Since \(X_0\in\mathcal S^n\), \(V_k=-\nabla_S f(X_k)\in\mathcal S^n\), and \(W_k=P(X_k-X_{k-1})\in\mathcal S^n\), we have
\[
X_{k+1}^T
=X_k^T+\eta_kV_k^T+\theta_kW_k^T
=X_k+\eta_kV_k+\theta_kW_k
=X_{k+1}.
\]
Thus \(X_k\in\mathcal S^n\) for every \(k\) by induction.
}

Let
\begin{equation}
R_{k}=\mathcal L_S(X_{k})-E
\label{eq:four7}
\end{equation}
denote the residual matrix at the $k$-th iteration. The primary search direction $V_{k}$ is chosen as the steepest descent direction of $f(X)$ restricted to the symmetric matrix space, where $P(\cdot)$ denotes the orthogonal projection onto $\mathcal S^n$ under the Frobenius inner product. The auxiliary direction $W_{k}$ is defined recursively based on previous descent information to enhance convergence efficiency.

For later use, define
\begin{equation}
G_k=\mathcal L_S(V_k),
\qquad
U_k=\mathcal L_S(W_k).
\label{eq:four21}
\end{equation}
The step-size parameters $(\eta_k,\theta_k)$ are determined by minimizing the residual norm over the search subspace spanned by $G_k$ and $U_k$. This subspace has dimension at most two; in the initial iteration or in degenerate cases, the minimization reduces to a one-dimensional line search. This framework ensures that the iterates remain symmetric, the residual norm is optimally reduced at each step, and the resulting method naturally extends the gradient-based approach to an optimal stepwise scheme in the symmetric matrix space.

In the following, we first derive the explicit expression of the gradient of $f(X)$, and then establish the optimality, monotonicity, and convergence properties of IAOP.

\begin{remark}
Under the symmetry constraint, the adjoint operator of the restricted operator $\mathcal L_S$ with respect to the Frobenius inner product is denoted by
\[
\mathcal L_S^*:\R^{n\times n}\rightarrow \mathcal S^n.
\]
According to the definition of the adjoint operator, for any $X\in\mathcal S^n$ and $Y\in\R^{n\times n}$, the equality
\begin{equation}
\inner{\mathcal L_S(X)}{Y}
=
\inner{X}{\mathcal L_S^*(Y)}
\label{eq:four8}
\end{equation}
must hold. {\color{red}
Indeed, for arbitrary \(X\in\mathcal S^n\) and \(Y\in\mathbb R^{n\times n}\),
\[
\begin{aligned}
\inner{\mathcal L_S(X)}{Y}
&=\operatorname{tr}\!\left((AXB+CXD)^TY\right)\\
&=\operatorname{tr}\!\left(X^T(A^TYB^T+C^TYD^T)\right)\\
&=\inner{X}{A^TYB^T+C^TYD^T}.
\end{aligned}
\]
Since \(P\) is the orthogonal projector onto \(\mathcal S^n\) and \(X\in\mathcal S^n\),
\[
\inner{X}{Z}=\inner{X}{P(Z)},\qquad Z\in\mathbb R^{n\times n}.
\]
Therefore,
\[
\inner{\mathcal L_S(X)}{Y}
=
\inner{X}{P(A^TYB^T+C^TYD^T)}.
\]
}
Consequently, the adjoint of the restricted operator is explicitly expressed as
\begin{equation}
\mathcal L_S^*(Y)
=
P(A^T Y B^T+C^T Y D^T).
\label{eq:four9}
\end{equation}
\end{remark}

\begin{theorem}
Let \(f(X)=\frac{1}{2}\normF{A X B+C X D-E}^{2}\), where \(X\in S^n\), and \(R=AXB+CXD-E\).
Then the gradient of $f$ on the symmetric matrix space $S^n$ is given by
\[
\nabla_{S} f(X)
=
P\left(A^{T} R B^{T}+C^{T} R D^{T}\right),
\]
Consequently,
\[
V_k=-\nabla_{S} f(X_k)
=
-P\left(A^{T} R_k B^{T}+C^{T} R_k D^{T}\right)
\]
is the steepest descent direction of $f$ restricted to the symmetric matrix space.
\end{theorem}

\begin{proof}
We start with the definition of the objective function
\[
f(X)
=
\frac{1}{2}\normF{A X B+C X D-E}^{2}
=
\frac{1}{2}\tr(R^{T}R).
\]
Taking the differential of $f(X)$, we have
\[
df
=
\frac{1}{2}\tr(dR^{T}R+R^{T}dR)
=
\tr(R^{T}dR).
\]
By the definition of the residual $R=AXB+CXD-E$, the differential of the residual is
\[
dR
=
A(dX)B+C(dX)D.
\]
Substituting $dR$ into the expression of $df$ gives
\[
df
=
\tr\left(R^{T}[A(dX)B+C(dX)D]\right).
\]
Using the cyclic property of the trace operator, we obtain
\[
\begin{aligned}
df
&=
\tr\left(R^{T}A(dX)B+R^{T}C(dX)D\right)  \\
&=
\tr\left(BR^{T}A(dX)+DR^{T}C(dX)\right)  \\
&=
\tr\left(\left(A^{T}RB^{T}+C^{T}RD^{T}\right)^{T}dX\right).
\end{aligned}
\]
Thus, the full-space gradient is
\[
\nabla f(X)=A^{T}RB^{T}+C^{T}RD^{T}.
\]

However, in problem \eqref{eq:four2}, the variable is restricted to the symmetric matrix space $S^n$.
Therefore, the gradient on $S^n$ is obtained by projecting the full-space gradient onto $S^n$
\[
\nabla_{S} f(X)
=
P(\nabla f(X))
=
P\left(A^{T}RB^{T}+C^{T}RD^{T}\right).
\]
Hence, at the $k$-th iteration,
\[
\nabla_{S} f(X_k)
=
P\left(A^{T}R_kB^{T}+C^{T}R_kD^{T}\right),
\]
and the steepest descent direction in the symmetric matrix space is
\[
V_k=-\nabla_{S} f(X_k).
\]
This completes the proof.
\end{proof}

\begin{theorem}
Here, $\eta_k$ and $\theta_k$ are given by \eqref{eq:four4}. If
\[
(\eta_k^*,\theta_k^*)
=
\operatorname*{arg\,min}_{\eta_k,\theta_k\in\R}
\Phi(\eta_k,\theta_k),
\]
where
\begin{equation}
\begin{aligned}
\Phi(\eta_k,\theta_k)
={}&
\eta_k^{2}\normF{G_k}^{2}
+\theta_k^{2}\normF{U_k}^{2}
+2\eta_k\inner{R_k}{G_k}
+2\theta_k\inner{R_k}{U_k}  \\
&+
2\eta_k\theta_k\inner{G_k}{U_k},
\end{aligned}
\label{eq:four10}
\end{equation}
then the residual norm $\normF{R_{k+1}}$ at the $k$-th iteration is minimized.
\end{theorem}

\begin{proof}
Substitute the iteration rule
\[
X_{k+1}=X_k+\eta_kV_k+\theta_kW_k
\]
into the restricted linear operator $\mathcal L_S(\cdot)$. Since $\mathcal L_S$ is linear, we have
\[
\begin{aligned}
\mathcal L_S(X_{k+1})
&=
\mathcal L_S(X_k+\eta_kV_k+\theta_kW_k)  \\
&=
\mathcal L_S(X_k)
+\mathcal L_S(\eta_kV_k)
+\mathcal L_S(\theta_kW_k)  \\
&=
\mathcal L_S(X_k)
+\eta_k\mathcal L_S(V_k)
+\theta_k\mathcal L_S(W_k).
\end{aligned}
\]
Using \eqref{eq:four21} we obtain
\[
\mathcal L_S(X_{k+1})
=
\mathcal L_S(X_k)+\eta_kG_k+\theta_kU_k.
\]
Subtracting $E$ from both sides and using $R_k=\mathcal L_S(X_k)-E$, it follows that
\[
\begin{aligned}
R_{k+1}
&=
\mathcal L_S(X_{k+1})-E  \\
&=
\mathcal L_S(X_k)+\eta_kG_k+\theta_kU_k-E  \\
&=
\mathcal L_S(X_k)-E+\eta_kG_k+\theta_kU_k  \\
&=
R_k+\eta_kG_k+\theta_kU_k.
\end{aligned}
\]
Now we expand the squared Frobenius norm in detail:
\[
\begin{aligned}
\normF{R_{k+1}}^{2}
={}&
\inner{R_{k+1}}{R_{k+1}}  \\
={}&
\inner{R_k+\eta_kG_k+\theta_kU_k}
{R_k+\eta_kG_k+\theta_kU_k}  \\
={}&
\inner{R_k}{R_k}
+\inner{R_k}{\eta_kG_k}
+\inner{R_k}{\theta_kU_k}  \\
&+
\inner{\eta_kG_k}{R_k}
+\inner{\eta_kG_k}{\eta_kG_k}
+\inner{\eta_kG_k}{\theta_kU_k}  \\
&+
\inner{\theta_kU_k}{R_k}
+\inner{\theta_kU_k}{\eta_kG_k}
+\inner{\theta_kU_k}{\theta_kU_k}.
\end{aligned}
\]
Using the bilinearity and symmetry of the Frobenius inner product, we further obtain
\[
\begin{aligned}
\normF{R_{k+1}}^{2}
={}&
\normF{R_k}^{2}
+\eta_k\inner{R_k}{G_k}
+\theta_k\inner{R_k}{U_k}  \\
&+
\eta_k\inner{G_k}{R_k}
+\eta_k^{2}\inner{G_k}{G_k}
+\eta_k\theta_k\inner{G_k}{U_k}  \\
&+
\theta_k\inner{U_k}{R_k}
+\eta_k\theta_k\inner{U_k}{G_k}
+\theta_k^{2}\inner{U_k}{U_k}.
\end{aligned}
\]

Since
\[
\inner{G_k}{R_k}=\inner{R_k}{G_k},
\qquad
\inner{U_k}{R_k}=\inner{R_k}{U_k},
\qquad
\inner{U_k}{G_k}=\inner{G_k}{U_k},
\]
\[
\inner{G_k}{G_k}=\normF{G_k}^{2},
\qquad
\inner{U_k}{U_k}=\normF{U_k}^{2},
\]
we get
\[
\begin{aligned}
\normF{R_{k+1}}^{2}
={}&
\normF{R_k}^{2}
+2\eta_k\inner{R_k}{G_k}
+2\theta_k\inner{R_k}{U_k}  \\
&+
\eta_k^{2}\normF{G_k}^{2}
+\theta_k^{2}\normF{U_k}^{2}
+2\eta_k\theta_k\inner{G_k}{U_k}.
\end{aligned}
\]

Therefore,
\[
\normF{R_{k+1}}^{2}
=
\normF{R_k}^{2}
+
\Phi(\eta_k,\theta_k).
\]
Since $\normF{R_k}^{2}$ is independent of $\eta_k$ and $\theta_k$, minimizing $\Phi(\eta_k,\theta_k)$ is equivalent to minimizing $\normF{R_{k+1}}^{2}$. Hence, the choice
\[
(\eta_k^*,\theta_k^*)
=
\operatorname*{arg\,min}_{\eta_k,\theta_k\in\R}
\Phi(\eta_k,\theta_k)
\]
minimizes the next residual norm $\normF{R_{k+1}}$ over the current two-dimensional search space.
\end{proof}

\begin{theorem}\label{thm:optimal_parameters}
Suppose that $G_k$ and $U_k$ are linearly independent. Then the two-dimensional minimization problem admits a unique minimizer given by
\begin{align}
\eta_k^*
&=
\frac{
\inner{R_k}{U_k}\inner{G_k}{U_k}
-
\inner{R_k}{G_k}\normF{U_k}^{2}
}
{
\normF{G_k}^{2}\normF{U_k}^{2}
-
\inner{G_k}{U_k}^{2}
},
\label{eq:four11}\\
\theta_k^*
&=
\frac{
\inner{R_k}{G_k}\inner{G_k}{U_k}
-
\inner{R_k}{U_k}\normF{G_k}^{2}
}
{
\normF{G_k}^{2}\normF{U_k}^{2}
-
\inner{G_k}{U_k}^{2}
}.
\label{eq:four12}
\end{align}
\end{theorem}

\begin{proof}
The minimum of $\Phi(\eta_k,\theta_k)$ satisfies the condition that the first-order partial derivatives are zero:
\[
\left\{
\begin{array}{l}
\dfrac{\partial \Phi}{\partial \eta_k}
=
2\eta_k\normF{G_k}^{2}
+2\inner{R_k}{G_k}
+2\theta_k\inner{G_k}{U_k}
=
0,\\[1ex]
\dfrac{\partial \Phi}{\partial \theta_k}
=
2\theta_k\normF{U_k}^{2}
+2\inner{R_k}{U_k}
+2\eta_k\inner{G_k}{U_k}
=
0.
\end{array}
\right.
\]
Dividing both equations by $2$ gives
\[
\left\{
\begin{array}{l}
\normF{G_k}^{2}\eta_k+\inner{G_k}{U_k}\theta_k
=
-\inner{R_k}{G_k},\\[1ex]
\inner{G_k}{U_k}\eta_k+\normF{U_k}^{2}\theta_k
=
-\inner{R_k}{U_k}.
\end{array}
\right.
\]
Since $G_k$ and $U_k$ are linearly independent, the Cauchy--Schwarz inequality yields
\[
\detm
\left[
\begin{array}{cc}
\normF{G_k}^{2} & \inner{G_k}{U_k} \\
\inner{G_k}{U_k} & \normF{U_k}^{2}
\end{array}
\right]
=
\normF{G_k}^{2}\normF{U_k}^{2}
-
\inner{G_k}{U_k}^{2}
>0.
\]
Thus, the linear system has a unique solution. Solving this system gives the optimal step-size parameters in \eqref{eq:four11} and \eqref{eq:four12}.

To verify that this solution is a strict minimum, we consider the Hessian matrix of $\Phi(\eta_k,\theta_k)$:
\[
\mathcal H
=
\left[
\begin{array}{cc}
\dfrac{\partial^{2}\Phi}{\partial \eta_k^{2}}
&
\dfrac{\partial^{2}\Phi}{\partial \eta_k\partial\theta_k}
\\[1ex]
\dfrac{\partial^{2}\Phi}{\partial \theta_k\partial\eta_k}
&
\dfrac{\partial^{2}\Phi}{\partial \theta_k^{2}}
\end{array}
\right]
=
\left[
\begin{array}{cc}
2\normF{G_k}^{2}
&
2\inner{G_k}{U_k}
\\
2\inner{G_k}{U_k}
&
2\normF{U_k}^{2}
\end{array}
\right].
\]
The positive definiteness of $\mathcal H$ follows from
\[
2\normF{G_k}^{2}>0
\]
and
\[
\detm(\mathcal H)
=
4\left(
\normF{G_k}^{2}\normF{U_k}^{2}
-
\inner{G_k}{U_k}^{2}
\right)
>0.
\]
Therefore, $(\eta_k^*,\theta_k^*)$ is a strict minimum point of $\Phi(\eta_k,\theta_k)$, and the corresponding $\normF{R_{k+1}}^{2}$ achieves the minimal value in the current iteration step.
\end{proof}

\begin{remark}
{\color{red}
Let \(\varepsilon_{\rm mach}\) denote the machine precision and set
\[
\tau_{\rm dep}=\sqrt{\varepsilon_{\rm mach}}.
\]
The cases \(G_k=\mathbf0\) and \(U_k=\mathbf0\) are handled before testing near dependence. If \(G_k=\mathbf0\), then
\[
\inner{R_k}{G_k}
=
\inner{\mathcal L_S^*(R_k)}{V_k}
=
-\normF{\nabla_S f(X_k)}^2,
\]
so \(\nabla_S f(X_k)=\mathbf0\) and the iteration terminates. If \(U_k=\mathbf0\), the auxiliary direction contains no new residual information and the exact one-dimensional step is used:
\[
\eta_k
=
-\frac{\inner{R_k}{G_k}}{\normF{G_k}^{2}},
\qquad
\theta_k=0.
\]

For \(G_k\ne\mathbf0\) and \(U_k\ne\mathbf0\), define
\[
\delta_k
=
\max\left\{
0,\,
1-\frac{\inner{G_k}{U_k}^{2}}
{\normF{G_k}^{2}\normF{U_k}^{2}}
\right\}.
\]
The quantity \(\delta_k\) is dimensionless and equals zero when \(G_k\) and \(U_k\) are linearly dependent. If \(\delta_k\le\tau_{\rm dep}\), the same one-dimensional exact line-search step is used. Otherwise, define
\[
c_k=\frac{\inner{G_k}{U_k}}{\normF{G_k}^{2}},
\qquad
\widehat U_k=U_k-c_kG_k.
\]
Because \(G_k\) and \(\widehat U_k\) are orthogonal, the two optimal parameters are evaluated as
\[
\theta_k
=
-\frac{\inner{R_k}{\widehat U_k}}{\normF{\widehat U_k}^{2}},
\qquad
\eta_k
=
-\frac{\inner{R_k}{G_k}}{\normF{G_k}^{2}}
-c_k\theta_k.
\]
These formulas are algebraically equivalent to the \(2\times2\) Gram system in Theorem~\ref{thm:optimal_parameters} and avoid division by a nearly singular Gram determinant.
}
\end{remark}

\begin{theorem}
Assume that $G_k$ and $U_k$ are linearly independent, $\eta_k$ and $\theta_k$ are chosen as the optimal step-size parameters in \eqref{eq:four11} and \eqref{eq:four12}. Then the residual norm decreases strictly, that is,
\[
\normF{R_{k+1}}^{2}<\normF{R_k}^{2}.
\]
\end{theorem}

\begin{proof}
Substituting the optimal step-size parameters
\[
\eta_k^*
=
\frac{
\inner{R_k}{U_k}\inner{G_k}{U_k}
-
\inner{R_k}{G_k}\normF{U_k}^{2}
}
{
\normF{G_k}^{2}\normF{U_k}^{2}
-
\inner{G_k}{U_k}^{2}
},
\]
and
\[
\theta_k^*
=
\frac{
\inner{R_k}{G_k}\inner{G_k}{U_k}
-
\inner{R_k}{U_k}\normF{G_k}^{2}
}
{
\normF{G_k}^{2}\normF{U_k}^{2}
-
\inner{G_k}{U_k}^{2}
}
\]
into \eqref{eq:four10}, we obtain
\[
\Phi(\eta_k^*,\theta_k^*)
=
-
\frac{
\normF{\inner{R_k}{G_k}U_k-\inner{R_k}{U_k}G_k}^{2}
}
{
\normF{G_k}^{2}\normF{U_k}^{2}
-
\inner{G_k}{U_k}^{2}
}.
\]
{\color{red}
The denominator is positive because \(G_k\) and \(U_k\) are linearly independent. For the numerator, note that
\[
\inner{R_k}{G_k}
=
\inner{\mathcal L_S^*(R_k)}{V_k}
=
-\normF{\nabla_S f(X_k)}^2.
\]
At a nonstationary iterate this quantity is nonzero. Since \(G_k\) and \(U_k\) are linearly independent, the vector
\(\inner{R_k}{G_k}U_k-\inner{R_k}{U_k}G_k\)
can vanish only if both scalar coefficients vanish, which is impossible when \(\nabla_S f(X_k)\ne0\). Thus the numerator is positive. If \(\nabla_S f(X_k)=0\), the algorithm stops by the first-order optimality condition. Hence
}
\[
\Phi(\eta_k^*,\theta_k^*)<0.
\]
Combining this with
\[
\Phi(\eta_k,\theta_k)
=
\normF{R_{k+1}}^{2}
-
\normF{R_k}^{2},
\]
we get
\[
\normF{R_{k+1}}^{2}
=
\normF{R_k}^{2}
+
\Phi(\eta_k^*,\theta_k^*)
<
\normF{R_k}^{2}.
\]
This proves the strict decrease of the residual norm.
\end{proof}

{\color{red}
On the basis of the preceding analysis, we now derive a conservative bound for the convergence rate of IAOP. Assume that \(\mathcal L_S\) is injective on \(\mathcal S^n\). Define
\[
\sigma_{\min}
=
\inf_{\mathbf0\ne Z\in\mathcal S^n}
\frac{\normF{\mathcal L_S(Z)}}{\normF{Z}},
\qquad
\sigma_{\max}
=
\sup_{\mathbf0\ne Z\in\mathcal S^n}
\frac{\normF{\mathcal L_S(Z)}}{\normF{Z}}.
\]
Equivalently, \(\sigma_{\min}\) and \(\sigma_{\max}\) are the smallest and largest singular values of the restricted linear operator \(\mathcal L_S\) with respect to the Frobenius inner products. The induced operator norm is therefore
\[
\norm{\mathcal L_S}_{F\to F}=\sigma_{\max}.
\]
Under injectivity, \(0<\sigma_{\min}\le\sigma_{\max}\).
}
Let $\{X_k\}\subset\mathcal S^n$ be generated by IAOP and substitute \eqref{eq:four11} and \eqref{eq:four12} into \eqref{eq:four4}, that is,
\[
X_{k+1}=X_k+\eta_k^*V_k+\theta_k^*W_k,
\]
where
\[
R_k=\mathcal L_S(X_k)-E,
\qquad
g_k=\mathcal L_S^*(R_k),
\qquad
V_k=-g_k,
\qquad
W_k\in\mathcal S^n.
\]
Here
\[
\mathcal L_S^*(Y)=P(A^TYB^T+C^TYD^T)
\]
is the adjoint of $\mathcal L_S$ under the Frobenius inner product.

\begin{theorem}
The objective gap of IAOP satisfies the conservative linear convergence bound
\[
f(X_{k+1})-f(X_{\mathrm{sym}}^*)
\leq
\gamma
\left[
f(X_k)-f(X_{\mathrm{sym}}^*)
\right],
\]
where
\[
\gamma
=
1-\frac{\sigma_{\min}^{2}}{\sigma_{\max}^{2}}
\in [0,1).
\]
\rev{Consequently,
\[
f(X_k)\rightarrow f(X_{\mathrm{sym}}^*),
\qquad
X_k\rightarrow X_{\mathrm{sym}}^*.
\]
If
\[
R_{\mathrm{sym}}^*
=
\mathcal L_S(X_{\mathrm{sym}}^*)-E,
\]
then
\[
\normF{R_k}\rightarrow\normF{R_{\mathrm{sym}}^*}.
\]
For an inconsistent symmetric least-squares problem, \(\normF{R_{\mathrm{sym}}^*}\) is generally positive; thus the theorem does not assert \(\normF{R_k}\to0\).}
\end{theorem}

\begin{proof}
Since $\mathcal L_S$ is injective on the finite-dimensional space $\mathcal S^n$, its minimum singular value on $\mathcal S^n$ is positive. Hence
\[
\normF{\mathcal L_S(Z)}
\geq
\sigma_{\min}\normF{Z},
\qquad
\forall Z\in\mathcal S^n.
\]
The Hessian of the quadratic objective $f$ is the constant operator $\mathcal L_S^*\mathcal L_S$. For any nonzero $Z\in\mathcal S^n$, we have
\[
\inner{\mathcal L_S^*\mathcal L_S(Z)}{Z}
=
\inner{\mathcal L_S(Z)}{\mathcal L_S(Z)}
=
\normF{\mathcal L_S(Z)}^{2}
\geq
\sigma_{\min}^{2}\normF{Z}^{2}
>0.
\]
Therefore, $\mathcal L_S^*\mathcal L_S$ is positive definite on $\mathcal S^n$, and $f$ is strongly convex on $\mathcal S^n$ with modulus $\sigma_{\min}^{2}$. Thus, the minimizer $X_{\mathrm{sym}}^*$ exists and is unique. Let $R_{\mathrm{sym}}^*=\mathcal L_S(X_{\mathrm{sym}}^*)-E$. Since $X_{\mathrm{sym}}^*$ is the minimizer of $f$ on $\mathcal S^n$, it satisfies the first-order optimality condition $\mathcal L_S^*(R_{\mathrm{sym}}^*)=\mathbf{0}$. Define $E_k=X_k-X_{\mathrm{sym}}^*$. Since both $X_k$ and $X_{\mathrm{sym}}^*$ belong to $\mathcal S^n$, we have $E_k\in\mathcal S^n$.
By the linearity of $\mathcal L_S$, it follows that
\[
R_k
=
\mathcal L_S(X_k)-E
=
\mathcal L_S(X_{\mathrm{sym}}^*+E_k)-E
=
R_{\mathrm{sym}}^*+\mathcal L_S(E_k).
\]
Consequently,
\[
\begin{aligned}
f(X_k)-f(X_{\mathrm{sym}}^*)
&=
\frac{1}{2}\normF{R_k}^{2}
-
\frac{1}{2}\normF{R_{\mathrm{sym}}^*}^{2}  \\
&=
\frac{1}{2}\normF{R_{\mathrm{sym}}^*+\mathcal L_S(E_k)}^{2}
-
\frac{1}{2}\normF{R_{\mathrm{sym}}^*}^{2}  \\
&=
\inner{R_{\mathrm{sym}}^*}{\mathcal L_S(E_k)}
+
\frac{1}{2}\normF{\mathcal L_S(E_k)}^{2}.
\end{aligned}
\]
Using the definition of the adjoint operator and the fact that $E_k\in\mathcal S^n$, we obtain
\[
\inner{R_{\mathrm{sym}}^*}{\mathcal L_S(E_k)}
=
\inner{\mathcal L_S^*(R_{\mathrm{sym}}^*)}{E_k}
=
0.
\]
Hence
\begin{equation}
f(X_k)-f(X_{\mathrm{sym}}^*)
=
\frac{1}{2}\normF{\mathcal L_S(E_k)}^{2}.
\label{eq:four13}
\end{equation}

Next, since $(\eta_k^*,\theta_k^*)$ minimizes the residual norm over the two-dimensional subspace generated by $V_k$ and $W_k$, the choice $t=0$ is admissible. Therefore, for every $s\in\R$,
\[
\normF{
R_k+\eta_k^*\mathcal L_S(V_k)+\theta_k^*\mathcal L_S(W_k)
}^{2}
\leq
\normF{
R_k+s\mathcal L_S(V_k)
}^{2}.
\]
Thus,
\begin{equation}
f(X_{k+1})
\leq
\min_{s\in\R}
\frac{1}{2}
\normF{R_k+s\mathcal L_S(V_k)}^{2}.
\label{eq:four14}
\end{equation}
This inequality follows only from the inclusion
\[
\{\,s\mathcal L_S(V_k):s\in\R\,\}
\subset
\{\,s\mathcal L_S(V_k)+t\mathcal L_S(W_k):s,t\in\R\,\}.
\]
Hence, IAOP is at least as effective as the optimal one-dimensional search along $V_k$. This comparison is used only to obtain a conservative convergence bound.
Since $V_k=-g_k$, we have $\mathcal L_S(V_k)=-\mathcal L_S(g_k)$. Therefore,
\[
\frac{1}{2}\normF{R_k+s\mathcal L_S(V_k)}^{2}
=
\frac{1}{2}\normF{R_k-s\mathcal L_S(g_k)}^{2}.
\]
Expanding the right-hand side gives
\[
\begin{aligned}
\frac{1}{2}\normF{R_k-s\mathcal L_S(g_k)}^{2}
&=
\frac{1}{2}\normF{R_k}^{2}
-
s\inner{R_k}{\mathcal L_S(g_k)}
+
\frac{s^{2}}{2}\normF{\mathcal L_S(g_k)}^{2}.
\end{aligned}
\]
By the adjoint relation and the definition $g_k=\mathcal L_S^*(R_k)$, we have
\[
\inner{R_k}{\mathcal L_S(g_k)}
=
\inner{\mathcal L_S^*(R_k)}{g_k}
=
\inner{g_k}{g_k}
=
\normF{g_k}^{2}.
\]
Therefore,
\begin{equation}
\frac{1}{2}\normF{R_k-s\mathcal L_S(g_k)}^{2}
=
f(X_k)
-
s\normF{g_k}^{2}
+
\frac{s^{2}}{2}\normF{\mathcal L_S(g_k)}^{2}.
\label{eq:four15}
\end{equation}

If $g_k=\mathbf{0}$, then $\mathcal L_S^*(R_k)=\mathbf{0}$, so $X_k$ satisfies the first-order optimality condition. Since $f$ is strongly convex on $\mathcal S^n$, the minimizer is unique, and hence $X_k=X_{\mathrm{sym}}^*$. In this case, the conclusion is immediate.

Now assume $g_k\ne\mathbf{0}$. Since $g_k\in\mathcal S^n$ and $\mathcal L_S$ is injective on $\mathcal S^n$, we have $\mathcal L_S(g_k)\ne\mathbf{0}$. Hence, the quadratic function in \eqref{eq:four15} is minimized at
\[
s
=
\frac{\normF{g_k}^{2}}{\normF{\mathcal L_S(g_k)}^{2}}.
\]

Substituting this value into \eqref{eq:four15} and using \eqref{eq:four14}, we get
\begin{equation}
f(X_{k+1})
\leq
f(X_k)
-
\frac{\normF{g_k}^{4}}
{2\normF{\mathcal L_S(g_k)}^{2}}.
\label{eq:four16}
\end{equation}
\rev{Since \(\sigma_{\max}=\norm{\mathcal L_S}_{F\to F}\), we have}
\[
\normF{\mathcal L_S(g_k)}
\leq
\sigma_{\max}\normF{g_k}.
\]
Thus,
\begin{equation}
f(X_{k+1})
\leq
f(X_k)
-
\frac{1}{2\sigma_{\max}^{2}}\normF{g_k}^{2}.
\label{eq:four17}
\end{equation}

It remains to relate $\normF{g_k}$ to the optimality gap. From $R_k=R_{\mathrm{sym}}^*+\mathcal L_S(E_k)$ and $\mathcal L_S^*(R_{\mathrm{sym}}^*)=\mathbf{0}$, we have
\[
g_k
=
\mathcal L_S^*(R_k)
=
\mathcal L_S^*\mathcal L_S(E_k).
\]
For any $Z\in\mathcal S^n$, the adjoint relation gives
\[
\inner{g_k}{Z}
=
\inner{\mathcal L_S^*\mathcal L_S(E_k)}{Z}
=
\inner{\mathcal L_S(E_k)}{\mathcal L_S(Z)}.
\]
Taking $Z=E_k$, which is admissible because $E_k\in\mathcal S^n$, yields
\begin{equation}
\inner{g_k}{E_k}
=
\normF{\mathcal L_S(E_k)}^{2}.
\label{eq:four18}
\end{equation}
By the Cauchy--Schwarz inequality,
\[
\normF{\mathcal L_S(E_k)}^{2}
=
\inner{g_k}{E_k}
\leq
\normF{g_k}\normF{E_k}.
\]
Moreover, the lower singular value bound gives
\[
\normF{\mathcal L_S(E_k)}
\geq
\sigma_{\min}\normF{E_k},
\]
or equivalently,
\[
\normF{E_k}
\leq
\frac{1}{\sigma_{\min}}
\normF{\mathcal L_S(E_k)}.
\]
Combining the last two inequalities gives
\[
\normF{\mathcal L_S(E_k)}^{2}
\leq
\frac{1}{\sigma_{\min}}
\normF{g_k}
\normF{\mathcal L_S(E_k)}.
\]
If $E_k=\mathbf{0}$, then $X_k=X_{\mathrm{sym}}^*$ and there is nothing to prove. Otherwise, $\mathcal L_S(E_k)\ne\mathbf{0}$, and we may divide by $\normF{\mathcal L_S(E_k)}$. Hence
\[
\normF{g_k}
\geq
\sigma_{\min}
\normF{\mathcal L_S(E_k)}.
\]
Consequently,
\[
\normF{g_k}^{2}
\geq
\sigma_{\min}^{2}
\normF{\mathcal L_S(E_k)}^{2}.
\]
Using \eqref{eq:four13}, we obtain
\begin{equation}
\normF{g_k}^{2}
\geq
2\sigma_{\min}^{2}
\left[
f(X_k)-f(X_{\mathrm{sym}}^*)
\right].
\label{eq:four19}
\end{equation}

Substituting \eqref{eq:four19} into \eqref{eq:four17} gives
\[
\begin{aligned}
f(X_{k+1})
&\leq
f(X_k)
-
\frac{1}{2\sigma_{\max}^{2}}
\normF{g_k}^{2}  \\
&\leq
f(X_k)
-
\frac{\sigma_{\min}^{2}}{\sigma_{\max}^{2}}
\left[
f(X_k)-f(X_{\mathrm{sym}}^*)
\right].
\end{aligned}
\]
Therefore,
\[
f(X_{k+1})-f(X_{\mathrm{sym}}^*)
\leq
\left(
1-\frac{\sigma_{\min}^{2}}{\sigma_{\max}^{2}}
\right)
\left[
f(X_k)-f(X_{\mathrm{sym}}^*)
\right].
\]
Since $0<\sigma_{\min}\leq\sigma_{\max}$, the factor satisfies
\[
0\leq
1-\frac{\sigma_{\min}^{2}}{\sigma_{\max}^{2}}
<1.
\]
Hence, $f(X_k)-f(X_{\mathrm{sym}}^*)$ converges to zero linearly in the conservative bound sense.

Finally, by \eqref{eq:four13} and the lower singular value bound,
\[
\begin{aligned}
f(X_k)-f(X_{\mathrm{sym}}^*)
&=
\frac{1}{2}\normF{\mathcal L_S(E_k)}^{2}  \\
&\geq
\frac{\sigma_{\min}^{2}}{2}
\normF{E_k}^{2}  \\
&=
\frac{\sigma_{\min}^{2}}{2}
\normF{X_k-X_{\mathrm{sym}}^*}^{2}.
\end{aligned}
\]
Since the left-hand side tends to zero, it follows that
\[
\normF{X_k-X_{\mathrm{sym}}^*}
\rightarrow 0.
\]
Therefore,
\[
X_k\rightarrow X_{\mathrm{sym}}^*.
\]
\rev{Moreover,
\[
\normF{R_k}^{2}
-
\normF{R_{\mathrm{sym}}^*}^{2}
=
2\left[
f(X_k)-f(X_{\mathrm{sym}}^*)
\right]
\rightarrow0.
\]
Hence
\[
\normF{R_k}
\rightarrow
\normF{R_{\mathrm{sym}}^*},
\]
and this limiting residual need not be zero when the equation is inconsistent on the symmetric subspace.}
This completes the proof.
\end{proof}

\begin{remark}
The factor
\[
1-\frac{\sigma_{\min}^{2}}{\sigma_{\max}^{2}}
\]
is a conservative convergence bound for IAOP, rather than an exact convergence factor of the two-parameter iteration. It is inherited from the optimal one-dimensional steepest descent step contained in IAOP search space. This factor is determined by the condition number of the restricted operator $\mathcal L_S$ on the symmetric subspace,
\[
\kappa(\mathcal L_S)=\frac{\sigma_{\max}}{\sigma_{\min}}.
\]
A larger value of $\kappa(\mathcal L_S)$ leads to a factor closer to one, and hence to a more conservative theoretical convergence estimate.
\end{remark}

\begin{remark}
{\color{red}
The preceding factor is intentionally only a simple global bound. A sharper comparison is obtained from the exact line search along the negative projected gradient. For the quadratic objective, with
\[
\mu=\frac{\sigma_{\max}^2}{\sigma_{\min}^2},
\]
the classical exact-line-search steepest-descent factor is
\[
\rho_{\rm SD}
=
\left(\frac{\mu-1}{\mu+1}\right)^2
=
\left(
\frac{\sigma_{\max}^2-\sigma_{\min}^2}
{\sigma_{\max}^2+\sigma_{\min}^2}
\right)^2.
\]
Moreover, if
\[
\widehat U_k
=
U_k-\frac{\inner{G_k}{U_k}}{\normF{G_k}^2}G_k
\ne0,
\]
the two-direction minimization gives the exact decomposition
\[
f(X_{k+1})
=
f(X_k)
-\frac{\normF{g_k}^4}{2\normF{\mathcal L_S(g_k)}^2}
-\frac{\inner{R_k}{\widehat U_k}^2}{2\normF{\widehat U_k}^2}.
\]
Thus the second direction contributes an additional nonnegative decrease beyond the one-dimensional exact line search. Without a uniform lower bound on this additional term, however, we do not claim a uniformly better worst-case contraction factor than steepest descent.
}
\end{remark}

\subsection{Implementation of IAOP}
\rev{For clarity, Algorithm~\ref{alg:iaop} summarizes the implementable form of IAOP after the theoretical analysis. The dependence test in Remark~3.5 is used only to protect the two-parameter calculation when the two residual directions are nearly linearly dependent.}

{\color{red}
\begin{algorithm}[htbp]
\caption{IAOP for the least-squares symmetric approximation}
\label{alg:iaop}
\begin{algorithmic}[1]
\Require \(X_0\in\mathcal S^n\); relative projected-gradient tolerance \(\tau_g>0\); dependence tolerance \(\tau_{\rm dep}>0\).
\State \(R_0=\mathcal L_S(X_0)-E\), \(g_0=\mathcal L_S^*(R_0)\), \(\gamma_0=\normF{g_0}\).
\If{\(\gamma_0=0\)}
    \State \Return \(X_0\).
\EndIf
\For{\(k=0,1,2,\ldots\)}
    \State \(g_k=\mathcal L_S^*(R_k)\).
    \If{\(\normF{g_k}/\gamma_0\le\tau_g\)}
        \State \Return \(X_k\).
    \EndIf
    \State \(V_k=-g_k\), \(G_k=\mathcal L_S(V_k)\).
    \If{\(k=0\)}
        \State \(W_k=\mathbf0\), \(U_k=\mathbf0\), \(\theta_k=0\).
        \State \(\displaystyle \eta_k=-\frac{\inner{R_k}{G_k}}{\normF{G_k}^{2}}\).
    \Else
        \State \(W_k=P(X_k-X_{k-1})\), \(U_k=\mathcal L_S(W_k)\).
        \If{\(U_k=\mathbf0\)}
            \State \(\displaystyle \eta_k=-\frac{\inner{R_k}{G_k}}{\normF{G_k}^{2}}\), \(\theta_k=0\).
        \Else
            \State \(\displaystyle
            \delta_k=
            \max\left\{0,\,
            1-\frac{\inner{G_k}{U_k}^{2}}
            {\normF{G_k}^{2}\normF{U_k}^{2}}
            \right\}.
            \)
            \If{\(\delta_k\le\tau_{\rm dep}\)}
                \State \(\displaystyle \eta_k=-\frac{\inner{R_k}{G_k}}{\normF{G_k}^{2}}\), \(\theta_k=0\).
            \Else
                \State \(\displaystyle c_k=\frac{\inner{G_k}{U_k}}{\normF{G_k}^{2}}\), \(\widehat U_k=U_k-c_kG_k\).
                \State \(\displaystyle
                \theta_k=-\frac{\inner{R_k}{\widehat U_k}}{\normF{\widehat U_k}^{2}},
                \qquad
                \eta_k=-\frac{\inner{R_k}{G_k}}{\normF{G_k}^{2}}-c_k\theta_k.
                \)
            \EndIf
        \EndIf
    \EndIf
    \State \(X_{k+1}=X_k+\eta_kV_k+\theta_kW_k\).
    \State \(R_{k+1}=\mathcal L_S(X_{k+1})-E\).
\EndFor
\end{algorithmic}
\end{algorithm}
}
\FloatBarrier

\section{Numerical Experiments}
\label{sec:numerical}

In this section, numerical examples are presented to illustrate the effectiveness of IAOP for computing optimal symmetric approximation solutions of generalized Sylvester matrix equations. All experiments are carried out in matrix form, and the residual norm is measured by the Frobenius norm.

\rev{For an inconsistent least-squares problem the residual norm generally converges to a positive value, so it is not used as the stopping criterion. Let \(\tau_g>0\) denote a prescribed relative projected-gradient tolerance. We use
\[
\operatorname{RelGrad}_k
=
\frac{\normF{\mathcal L_S^*(R_k)}}{\normF{\mathcal L_S^*(R_0)}},
\]
and stop when \(\operatorname{RelGrad}_k\le\tau_g\). The iteration index \(k\) refers to the iterate \(X_k\), with \(X_0=0\).}

\begin{example}
\label{ex:comparison}
To further evaluate the performance of IAOP for computing the optimal symmetric approximation, we consider the generalized Sylvester matrix equation
\[
AXB+CXD=E,
\]
where $A,B,C,D,E\in\mathbb{R}^{4\times4}$. The non-symmetric coefficient matrices are given as follows:
\[
A=
\begin{bmatrix}
2.0&0.8&-0.3&0.1\\
0.4&1.5&0.6&-0.2\\
-0.1&0.3&2.2&0.5\\
0.2&-0.4&0.1&1.8
\end{bmatrix},
\]
\[
B=
\begin{bmatrix}
1.5&0.2&-0.4&0.6\\
-0.3&2.1&0.1&0.4\\
0.5&-0.2&1.8&-0.1\\
0.1&0.4&0.2&2.0
\end{bmatrix},
\]
\[
C=
\begin{bmatrix}
1.1&-0.5&0.2&0.4\\
0.3&0.9&-0.1&0.6\\
-0.2&0.4&1.3&0.2\\
0.5&0.1&-0.3&1.0
\end{bmatrix},
\]
\[
D=
\begin{bmatrix}
2.2&0.1&0.5&-0.3\\
0.4&1.8&0.2&0.1\\
-0.1&0.6&2.0&0.4\\
0.3&-0.2&0.1&1.5
\end{bmatrix}.
\]

The right-hand side matrix is generated by
\[
E=AX^{*}B+CX^{*}D,
\]
where
\[
X^{*}=
\begin{bmatrix}
2.0000&1.0400&-1.0600&0.5200\\
-0.7500&4.0000&0.8500&-0.2400\\
0.9600&3.9400&0.0000&1.4300\\
0.4800&-0.3700&1.1600&2.5000
\end{bmatrix}.
\]
Since $X^{*}$ is not symmetric, the equation has an exact solution in the full matrix space but is generally inconsistent in the symmetric subspace. Hence, this example aims to compute the optimal symmetric approximation $X_{\mathrm{sym}}^{*}$.

{\color{red}
For comparison, three standard first-order/inertial baselines are applied to the same symmetric least-squares objective. For background on numerical and iterative least-squares methods, see \cite{Bjorck1996}. Let
\[
g_k=\mathcal L_S^*(R_k)=\nabla_S f(X_k).
\]
Because \(g_k\in\mathcal S^n\), all three iterations remain in the symmetric subspace when initialized with a symmetric matrix.

The fixed-step projected-gradient iteration (PGI) is
\[
X_{k+1}=X_k-\alpha_{\rm PG}g_k,
\qquad
\alpha_{\rm PG}
=
\frac{2}{\sigma_{\min}^2+\sigma_{\max}^2}.
\]
The step \(\alpha_{\rm PG}\) is the standard stationary gradient step associated with the Hessian spectral interval
\([\sigma_{\min}^2,\sigma_{\max}^2]\).

The projected steepest-descent method with exact line search (PSD-ELS) is
\[
X_{k+1}=X_k-s_kg_k,
\qquad
s_k
=
\frac{\normF{g_k}^{2}}
{\normF{\mathcal L_S(g_k)}^{2}}.
\]
The value \(s_k\) is the exact minimizer of \(f(X_k-sg_k)\) over \(s\in\mathbb R\).

The Polyak heavy-ball method (PHB) is \cite{Polyak1964}
\[
X_{k+1}
=
X_k-\alpha_{\rm HB}g_k
+\beta_{\rm HB}(X_k-X_{k-1}),
\qquad
X_{-1}=X_0,
\]
with
\[
\alpha_{\rm HB}
=
\frac{4}{(\sigma_{\max}+\sigma_{\min})^2},
\qquad
\beta_{\rm HB}
=
\left(
\frac{\sigma_{\max}-\sigma_{\min}}
{\sigma_{\max}+\sigma_{\min}}
\right)^2.
\]
}

Starting from $X_0=\mathbf{0}$ with $W_0=\mathbf{0}$, the computed optimal symmetric approximation is
\[
X_{\mathrm{sym}}^{*}=
\begin{bmatrix}
1.5309&0.4541&-0.3161&0.4379\\
0.4541&4.6577&2.7760&-0.2169\\
-0.3161&2.7760&-0.3360&1.3527\\
0.4379&-0.2169&1.3527&2.6707
\end{bmatrix}.
\]
The corresponding minimum residual norm is
\[
\|AX_{\mathrm{sym}}^{*}B+CX_{\mathrm{sym}}^{*}D-E\|_F=15.9288.
\]

{\color{red}
To verify this result independently, we solve the reduced least-squares problem in the \(n(n+1)/2=10\) symmetric coordinates. This gives
\[
X_{\rm ref}=
\begin{bmatrix}
1.53085056&0.45414570&-0.31612167&0.43789920\\
0.45414570&4.65772995&2.77604777&-0.21691048\\
-0.31612167&2.77604777&-0.33602565&1.35269163\\
0.43789920&-0.21691048&1.35269163&2.67066447
\end{bmatrix},
\]
which agrees with the reported \(X_{\mathrm{sym}}^*\) to four decimals. The reference residual is \(15.9288450824\) and
\[
\normF{\mathcal L_S^*(\mathcal L_S(X_{\rm ref})-E)}
=
3.98\times10^{-13}.
\]
For this problem, \(\sigma_{\min}=3.04246124\) and \(\sigma_{\max}=8.97347307\). All four iterative methods use the common stopping tolerance \(\tau_g=10^{-10}\).
}
\end{example}

{\color{red}
\begin{figure}[H]
\centering
\includegraphics[width=0.62\textwidth]{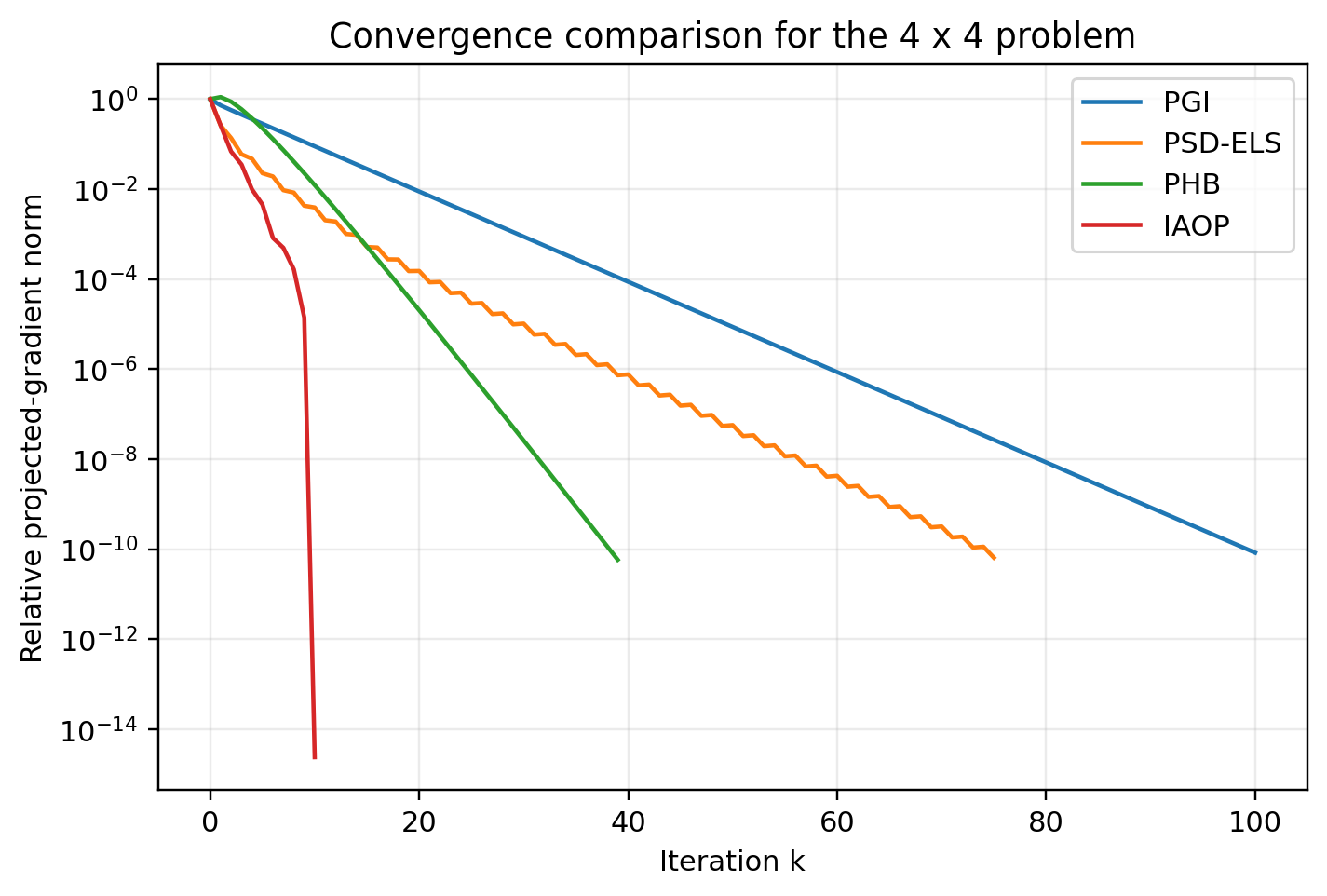}
\caption{Relative projected-gradient convergence for the \(4\times4\) comparison problem.}
\label{fig:convergence}
\end{figure}

\begin{table}[htbp]
\centering
\caption{Comparison for Example~\ref{ex:comparison} with the common stopping criterion \(\operatorname{RelGrad}\le10^{-10}\).}
\label{tab:comparison_example2}
\small
\begin{tabular}{lrrrr}
\hline
Method & Iter. & Residual & RelGrad & RelErr\\
\hline
PGI     & 100 & 15.9288450824 & $8.41\times10^{-11}$ & $5.68\times10^{-11}$\\
PSD-ELS & 75  & 15.9288450824 & $6.51\times10^{-11}$ & $3.16\times10^{-10}$\\
PHB     & 39  & 15.9288450824 & $5.86\times10^{-11}$ & $3.95\times10^{-11}$\\
IAOP    & 10  & 15.9288450824 & $2.41\times10^{-15}$ & $4.57\times10^{-15}$\\
\hline
\end{tabular}
\end{table}

The table shows that all methods converge to the same independently verified least-squares symmetric solution. On this \(4\times4\) test, IAOP reaches the common optimality tolerance in fewer iterations than the three first-order/inertial baselines. This comparison is intended to illustrate the effect of the locally optimized two-direction step for this problem; it is not claimed as a universal superiority result.
}

{\color{red}
\begin{example}
\label{ex:large}
To examine scalability without introducing a different model or an additional structural constraint, we use the same construction principle as in Example~\ref{ex:comparison}. Let \(J_n\) be the upper-shift matrix with ones on the first superdiagonal, and let \(t_i=(i-1)/(n-1)\). Define
\[
\begin{aligned}
A_n&=\operatorname{diag}(1+9t_i)+0.05J_n,\\
B_n&=\operatorname{diag}(0.8+4t_i)-0.04J_n^T,\\
C_n&=\operatorname{diag}(0.2+1.8t_i)+0.03J_n^T,\\
D_n&=\operatorname{diag}(0.5+2.5t_i)+0.02J_n.
\end{aligned}
\]
A nonsymmetric generating matrix is chosen as
\[
X_n^*=I+0.20J_n-0.05J_n^T+0.03J_n^2,
\qquad
E_n=A_nX_n^*B_n+C_nX_n^*D_n.
\]
Thus the large-scale test remains exactly the same least-squares symmetric approximation problem studied in this paper.

We compare IAOP with CGLS, a standard matrix-free least-squares iteration \cite{Bjorck1996}, using the same relative projected-gradient tolerance \(10^{-8}\).
\end{example}

\begin{table}[htbp]
\centering
\caption{Scalability comparison between IAOP and CGLS.}
\label{tab:large}
\small
\begin{tabular}{r|rr|rr}
\hline
&\multicolumn{2}{c|}{IAOP}&\multicolumn{2}{c}{CGLS}\\
\(n\)&Iter.&RelGrad&Iter.&RelGrad\\
\hline
20  &163&$9.66\times10^{-9}$&162&$3.95\times10^{-9}$\\
50  &304&$9.68\times10^{-9}$&300&$9.88\times10^{-9}$\\
100 &356&$9.17\times10^{-9}$&355&$9.02\times10^{-9}$\\
150 &380&$9.46\times10^{-9}$&379&$9.93\times10^{-9}$\\
200 &391&$9.91\times10^{-9}$&390&$9.89\times10^{-9}$\\
\hline
\end{tabular}
\end{table}

The purpose of this test is scalability rather than claiming that IAOP must outperform a standard Krylov method. Both methods reach the prescribed optimality tolerance up to \(n=200\), where the symmetric unknown has \(n(n+1)/2=20{,}100\) independent entries. A matrix-free application of \(\mathcal L_S\) or \(\mathcal L_S^*\) uses dense matrix products with leading cost \(O(n^3)\) and \(O(n^2)\) working storage. In contrast, an explicit reduced least-squares coefficient matrix based on the \(n(n+1)/2\) independent symmetric coordinates has dimension \(40000\times20100\) at \(n=200\) and would alone require about \(6.432\) GB in double precision, before any factorization workspace. Therefore, the matrix-form implementation avoids the main storage cost of an explicit reduced formulation.
}
\section{Conclusion}
\label{sec:conclusion}

In this paper, we proposed a symmetry-preserving optimal stepwise optimization method for the least-squares symmetric approximation of the generalized Sylvester matrix equation \(AXB+CXD=E\). The method constructs all search directions in the symmetric matrix subspace, determines two step-size parameters by local residual minimization, and therefore preserves symmetry \rev{without explicitly forming the Kronecker-product linear system}. Explicit parameter formulas were derived, and monotonic residual reduction as well as global convergence under the injectivity condition of the restricted operator were established. \rev{The numerical experiments independently verify the computed symmetric least-squares solution, show a reduced iteration count for IAOP relative to the three selected first-order/inertial baselines on the \(4\times4\) test, and demonstrate the applicability of the matrix-form iteration up to \(n=200\). The large-scale comparison with CGLS is used as a scalability assessment rather than as evidence of universal superiority over Krylov methods.}

\rev{Future work may consider extensions to positive-semidefinite, skew-symmetric, Toeplitz, and banded constraints. In particular, adding positive semidefiniteness changes the feasible set from a linear subspace to a convex cone and therefore requires a different constrained framework.}

%\section*{Funding}
%This work was supported by Guangdong Basic and Applied Basic Research Foundation of China (No.2026A1515012144).


\begin{thebibliography}{99}

\bibitem{Simoncini2016}
V. Simoncini, Computational Methods for Linear Matrix Equations,
SIAM Rev. 58 (3) (2016) 377--441,
\doi{10.1137/130912839}.

\bibitem{Antoulas2005}
A.C. Antoulas, Approximation of Large-Scale Dynamical Systems,
Society for Industrial and Applied Mathematics, 2005,
\doi{10.1137/1.9780898718713}.

\bibitem{Bjorck1996}
Å. Björck, Numerical Methods for Least Squares Problems,
Society for Industrial and Applied Mathematics, 1996,
\doi{10.1137/1.9781611971484}.

\bibitem{Ding2008}
F. Ding, P.-X. Liu, J. Ding,
Iterative solutions of the generalized Sylvester matrix equations by using the hierarchical identification principle,
Appl. Math. Comput. 197 (1) (2008) 41--50,
\doi{10.1016/j.amc.2007.07.040}.

\bibitem{Ke2017}
Y. Ke, C. Ma,
The alternating direction methods for solving the Sylvester-type matrix equation $AXB+CX^{T}D=E$,
J. Comput. Math. 35 (5) (2017) 620--641,
\doi{10.4208/jcm.1608-m2015-0430}.

\bibitem{PanLei2012}
H. Pan, Y. Lei,
Iterative method for the least squares problem of a matrix equation with tridiagonal matrix constraint,
Electron. J. Linear Algebra 23 (2012) 1001--1022,
\doi{10.13001/1081-3810.1571}.

\bibitem{Piccinini2025}
L. Piccinini, V. Simoncini,
Truncated LSQR for matrix least squares problems,
Comput. Optim. Appl. 91 (2) (2025) 905--932,
\doi{10.1007/s10589-024-00629-w}.

\bibitem{Fong2011}
D.C.-L. Fong, M.A. Saunders,
LSMR: An iterative algorithm for sparse least-squares problems,
SIAM J. Sci. Comput. 33 (5) (2011) 2950--2971,
\doi{10.1137/10079687X}.

\bibitem{WangZhangYu2008}
Q.-W. Wang, H.-S. Zhang, S.-W. Yu,
On solutions to the quaternion matrix equation $AXB+CYD=E$,
Electron. J. Linear Algebra 17 (2008) 343--358,
\doi{10.13001/1081-3810.1268}.

\bibitem{YuanWang2012}
S.-F. Yuan, Q.-W. Wang,
Two special kinds of least squares solutions for the quaternion matrix equation $AXB+CXD=E$,
Electron. J. Linear Algebra 23 (2012) 257--274,
\doi{10.13001/1081-3810.1519}.

\bibitem{Peng2005}
Y.-X. Peng, X.-Y. Hu, L. Zhang,
An iteration method for the symmetric solutions and the optimal approximation solution of the matrix equation $AXB=C$,
Appl. Math. Comput. 160 (3) (2005) 763--777,
\doi{10.1016/j.amc.2003.11.030}.

\bibitem{Liao2007}
A.-P. Liao, Y. Lei,
Optimal approximate solution of the matrix equation $AXB=C$ over symmetric matrices,
J. Comput. Math. 25 (5) (2007) 543--552,
\textcolor{red}{\doi{10.4208/jcm.v25.n5.p543}}.

\bibitem{Huang2007}
G.-X. Huang, F. Yin, K. Guo,
The general solutions on the minimum residual problem and the matrix nearness problem for symmetric matrices or anti-symmetric matrices,
Appl. Math. Comput. 194 (1) (2007) 85--91,
\doi{10.1016/j.amc.2007.04.041}.

\bibitem{Xie2016}
D. Xie, A.-B. Xu, Z.-Y. Peng,
Least-squares symmetric solution to the matrix equation $AXB=C$ with the norm inequality constraint,
Int. J. Comput. Math. 93 (9) (2016) 1564--1578,
\doi{10.1080/00207160.2015.1067310}.

\bibitem{ZhaoChenLiu2010}
L.-L. Zhao, G.-L. Chen, Q.-B. Liu,
Least squares $(P,Q)$-orthogonal symmetric solutions of the matrix equation and its optimal approximation,
Electron. J. Linear Algebra 20 (2010) 537--551,
\doi{10.13001/1081-3810.1392}.

\bibitem{Chen2010}
Y.-B. Chen, Z.-Y. Peng, T.-J. Zhou,
LSQR iterative common symmetric solutions to matrix equations $AXB=E$ and $CXD=F$,
Appl. Math. Comput. 217 (1) (2010) 230--236,
\doi{10.1016/j.amc.2010.05.053}.

\bibitem{Li2018}
C. Li, X. Duan, J. Li, S. Yu,
A new algorithm for the symmetric solution of the matrix equations $AXB=E$ and $CXD=F$,
Ann. Funct. Anal. 9 (1) (2018) 8--16,
\doi{10.1215/20088752-2017-0019}.

\bibitem{Yuan2019}
S.-F. Yuan, M.-Z. Li, Y. Tian,
Numerical algorithms for solving the least squares symmetric problem of matrix equation $AXB+CXD=E$,
Filomat 33 (6) (2019) 1649--1658,
\doi{10.2298/FIL1906649Y}.

\bibitem{Huang2017}
B.-H. Huang, C.-F. Ma,
Symmetric least squares solution of a class of Sylvester matrix equations via MINIRES algorithm,
J. Franklin Inst. 354 (14) (2017) 6381--6404,
\doi{10.1016/j.jfranklin.2017.08.004}.

\bibitem{Hajarian2018}
M. Hajarian,
Computing symmetric solutions of general Sylvester matrix equations via Lanczos version of biconjugate residual algorithm,
Comput. Math. Appl. 76 (4) (2018) 686--700,
\doi{10.1016/j.camwa.2018.05.010}.

\bibitem{Kittisopaporn2021}
A. Kittisopaporn, P. Chansangiam,
Approximated least-squares solutions of a generalized Sylvester-transpose matrix equation via gradient-descent iterative algorithm,
Adv. Difference Equ. 2021 (2021) 266,
\doi{10.1186/s13662-021-03427-4}.

\bibitem{Tansri2022}
K. Tansri, P. Chansangiam,
Conjugate gradient algorithm for least-squares solutions of a generalized Sylvester-transpose matrix equation,
Symmetry 14 (9) (2022) 1868,
\doi{10.3390/sym14091868}.

\bibitem{Xie2016a}
Y.-J. Xie, C.-F. Ma,
The accelerated gradient based iterative algorithm for solving a class of generalized Sylvester-transpose matrix equation,
Appl. Math. Comput. 273 (2016) 1257--1269,
\doi{10.1016/j.amc.2015.07.022}.

\bibitem{Huang2024}
Z. Huang, J. Cui,
Modified and accelerated relaxed gradient-based iterative algorithms for the complex conjugate and transpose matrix equations,
Numer. Algorithms 97 (4) (2024) 1955--2009,
\doi{10.1007/s11075-024-01775-2}.

\bibitem{Huang2018}
B.-H. Huang, C.-F. Ma,
An iterative algorithm for the least Frobenius norm least squares solution of a class of generalized coupled Sylvester-transpose linear matrix equations,
Appl. Math. Comput. 328 (2018) 58--74,
\doi{10.1016/j.amc.2018.01.020}.

\bibitem{BeikAhmadiAsl2015}
F.P.A. Beik, S. Ahmadi-Asl,
An iterative algorithm for $\eta$-(anti)-Hermitian least-squares solutions of quaternion matrix equations,
Electron. J. Linear Algebra 30 (2015) 372--401,
\doi{10.13001/1081-3810.2844}.

\bibitem{ChenChen2022JFI}
Z. Chen, X. Chen,
Modification on the convergence results of the Sylvester matrix equation $AX+XB=C$,
J. Franklin Inst. 359 (7) (2022) 3126--3147,
\doi{10.1016/j.jfranklin.2022.02.021}.

\bibitem{ChenChen2022CGB}
Z. Chen, X. Chen,
Conjugate gradient-based iterative algorithm for solving generalized periodic coupled Sylvester matrix equations,
J. Franklin Inst. 359 (17) (2022) 9925--9951,
\doi{10.1016/j.jfranklin.2022.09.049}.

\bibitem{Shirilord2025}
A. Shirilord, M. Dehghan,
An optimal stepwise optimization based approach to solve generalized linear matrix equation,
J. Franklin Inst. 362 (18) (2025) 108171,
\doi{10.1016/j.jfranklin.2025.108171}.


\bibitem{Shirilord2024Constrained}
\textcolor{red}{A. Shirilord, M. Dehghan,
Gradient-based iterative approach for solving constrained systems of linear matrix equations,
Comput. Appl. Math. 43 (4) (2024) 211,
\doi{10.1007/s40314-024-02687-6}.}

\bibitem{Shirilord2025ParameterFree}
\textcolor{red}{A. Shirilord, M. Dehghan,
Gradient descent-based parameter-free methods for solving coupled matrix equations and studying an application in dynamical systems,
Appl. Numer. Math. 212 (2025) 29--59,
\doi{10.1016/j.apnum.2025.01.011}.}

\bibitem{Dehghan2024AUT}
\textcolor{red}{M. Dehghan, G. Karamali, A. Shirilord,
An iterative scheme for a class of generalized Sylvester matrix equations,
AUT J. Math. Comput. 5 (3) (2024) 195--215,
\doi{10.22060/AJMC.2024.22444.1159}.}

\bibitem{Shirilord2025Image}
\textcolor{red}{A. Shirilord, M. Dehghan,
Solving a system of complex matrix equations using a gradient-based method and its application in image restoration,
Numer. Algorithms 98 (4) (2025) 1849--1896,
\doi{10.1007/s11075-024-01856-2}.}

\bibitem{Polyak1964}
\textcolor{red}{B.T. Polyak,
Some methods of speeding up the convergence of iteration methods,
USSR Comput. Math. Math. Phys. 4 (5) (1964) 1--17,
\doi{10.1016/0041-5553(64)90137-5}.}

\end{thebibliography}
\end{document}